\documentclass[11pt]{amsart}
\usepackage[margin=1.1in]{geometry}
\usepackage{amsmath,amssymb,amsthm}
\usepackage{mathtools}
\usepackage[hidelinks]{hyperref}
\numberwithin{equation}{section}
\newtheorem{theorem}{Theorem}[section]
\newtheorem{lemma}[theorem]{Lemma}
\newtheorem{proposition}[theorem]{Proposition}
\newtheorem{corollary}[theorem]{Corollary}
\newtheorem{conjecture}[theorem]{Conjecture}
\theoremstyle{definition}
\newtheorem{definition}[theorem]{Definition}
\theoremstyle{remark}

\DeclareMathOperator{\Sym}{Sym}
\DeclareMathOperator{\Tor}{Tor}

\DeclareMathOperator{\Alt}{Alt}
\DeclareMathOperator{\sgn}{sgn}
\DeclareMathOperator{\ct}{ct}
\DeclareMathOperator{\GL}{GL}
\DeclareMathOperator{\im}{im}
\DeclareMathOperator{\reg}{reg}
\newcommand{\m}{\mathfrak m}
\newcommand{\C}{\mathbb C}
\newcommand{\Schur}{\mathbf S}
\newcommand{\SymGroup}{\mathfrak S}
\newcommand{\bb}{\mathbf b}
\newcommand{\cc}{\mathbf c}
\title[Fourth Veronese embeddings of projective spaces]{Fourth Veronese embeddings of projective spaces}
\author{Thanh Vu}
\date{}
\begin{document}

\begin{abstract}
We prove that the fourth Veronese embeddings of projective spaces over a field of characteristic zero satisfy property $N_9$. This settles the Ottaviani--Paoletti conjecture for fourth Veronese embeddings. Our proof uses products of Koszul cycles, together with the representation theory of general linear groups and symmetric groups.
\end{abstract}
\maketitle

\section{Introduction}

Let $X$ be a smooth projective variety over an algebraically closed
field $k$ of characteristic zero and let $L$ be a very ample line
bundle on $X$. Thus $L$ defines an embedding
\[
    X\subseteq \mathbb P(H^0(X,L)^*).
\]
Let $T=\Sym H^0(X,L)$ and let
$R=R(L)=\bigoplus_{j\geq 0}H^0(X,L^{\otimes j})$.
Since the influential papers of Green \cite{Green1,Green2},
the syzygies of $R$ as a graded $T$-module have been studied
extensively. A basic principle is that, as $L$ becomes more ample,
the beginning of the minimal free resolution of $R$ becomes simpler.

For each $p,q$, let
$K_{p,q}(X,L)=\Tor_p^T(R,k)_{p+q}$.
The embedding of $X$ by $L$ satisfies property $N_0$ if it is
projectively normal, and it satisfies property $N_p$ if, in addition,
\[
    K_{i,q}(X,L)=0
    \quad \text{for } 1\leq i\leq p \text{ and } q\geq 2.
\]
In other words, the embedding is projectively normal, its ideal
is generated by quadrics if $p\geq1$, and the subsequent
syzygies are linear through homological degree $p$
(see \cite{GL1,Eis}).
The Green--Lazarsfeld index is the supremum of the integers $p$
for which property $N_p$ holds. For a smooth curve of genus $g$,
Green \cite{Green1} proved that $\deg L\geq 2g+1+p$ suffices
for property $N_p$.

When $\dim X\geq 2$, much less is known about the syzygies of
embeddings of $X$, even in the simplest case when $X=\mathbb P^n$.
Green's theorem implies that the $d$th Veronese embedding satisfies
property $N_d$ (see \cite[Introduction]{BCR1}).
The expected optimal bound is given by the following conjecture.

\begin{conjecture}[Ottaviani--Paoletti \cite{OP}]
The $d$th Veronese embedding of a projective space satisfies
property $N_{3d-3}$ for $d\geq 3$.
\end{conjecture}

Ottaviani and Paoletti \cite{OP} showed that
\[
    K_{3d-2,2}(\mathbb P^n,\mathcal O(d))\neq 0
\]
when $n\geq 2$ and $d\geq 3$. In particular, the conjecture is
sharp in these dimensions.

The conjecture is known for $\mathbb P^2$ by \cite{OP,BCR1}.
For arbitrary projective spaces, Bruns, Conca and R\"omer
\cite{BCR1} proved property $N_{d+1}$ in characteristic zero.
In \cite{Vu}, we proved the conjecture for third Veronese
embeddings. The case of the fourth Veronese embedding of
$\mathbb P^3$ was established in \cite[Theorem 2.6]{VuThesis}.
In this paper we settle the conjecture for fourth Veronese
embeddings in arbitrary dimension.

\begin{theorem}\label{thm:main}
The fourth Veronese embeddings of projective spaces over a field
of characteristic zero satisfy property $N_9$.
\end{theorem}

Together with the result of Ottaviani and Paoletti,
Theorem~\ref{thm:main} shows that the Green--Lazarsfeld
index of the fourth Veronese embedding of $\mathbb P^n$
is exactly $9$ for $n\geq2$.

We work over $k=\mathbb C$ throughout the proof. Indeed, the
Veronese rings and their Koszul complexes are defined over
$\mathbb Q$ and extension of the base field preserves the
graded Betti numbers. Thus the characteristic-zero statement
follows from the complex case.

To describe our approach, let $V$ be a finite-dimensional
vector space over $k$, and let
\[
    S=\Sym V=\bigoplus_{a\geq 0}S_a,
    \qquad S_a=\Sym^a V,
\]
and let $\m=S_+$ be the maximal homogeneous ideal of $S$.
For each positive integer $d$, the coordinate ring of the $d$th
Veronese embedding of $\mathbb P(V^*)$ is
\[
    S^{(d)}=\bigoplus_{j\geq 0}S_{jd},
\]
viewed as a graded module over $\Sym(S_d)$.

Following the notation of Bruns, Conca and R\"omer \cite{BCR1},
let $K_\bullet(\m^d)=K_\bullet(\m^d,S)$ be the Koszul complex
on a minimal homogeneous generating set of $\m^d$, or equivalently,
on a $k$-basis of $S_d$. Thus
\[
    K_p(\m^d)=S\otimes_k\bigwedge^p S_d.
\]
We denote by $H_p(\m^d)$ the $p$th homology of this complex.
We use the grading induced by the standard grading of $S$
and set $S_a=0$ for $a<0$. Thus
\[
    K_p(\m^d)_j=S_{j-pd}\otimes_k\bigwedge^p S_d.
\]
Comparing the Koszul complexes on $S_d$ over $S$ and over
$S^{(d)}$ gives (see \cite[Lemma 4.1]{BCR1})
\begin{equation}\label{eq:tor-koszul-general}
    K_{p,q}(\mathbb P(V^*),\mathcal O(d))
    \cong H_p(\m^d)_{(p+q)d}.
\end{equation}

We now outline the proof of Theorem~\ref{thm:main}. We denote by $Z_t$ and $B_t$
the modules of cycles and boundaries in $K_\bullet(\m^4)$. Throughout the paper, for a finitely generated graded $S$-module $M$, we denote by $\reg M$ its
Castelnuovo--Mumford regularity. 

\medskip
\noindent\textit{Step 1. Reduction to a product of Koszul cycles.}
The conjectured index $3d-3$ equals $9$ when $d=4$.
Since the Veronese ring is Cohen--Macaulay, it suffices
to establish the vanishing of $H_9(\m^4)_{4(9+q)}$ for
$q\geq2$ (see Proposition~\ref{prop:reduction}).
By \cite[Corollary 3.7]{BCR1}, $H_9(\m^4)_j=0$ for
$j\geq48$. Thus, it remains to show that
\[
    H_9(\m^4)_{44}=0,
\]
or equivalently, that $(Z_9)_{44}\subseteq B_9$.

The choice of the homological degrees $4$ and $5$ comes
from the regularity bounds of Bruns, Conca and R\"omer
\cite[Lemma 3.1 and Corollary 3.9]{BCR1}:
\[
    \reg Z_4\leq20,\qquad \reg Z_5\leq24.
\]
Since $20+24=44$, their result on the multiplication of
Koszul cycles \cite[Proposition 5.1]{BCR2}, together
with these regularity bounds, yields
\[
    (Z_9)_{44}=(Z_4)_{20}(Z_5)_{24}.
\]
Let $L_1$ be the linear span of the linear one-cycles
\[
    z_b(x,y)=x[by]-y[bx],
\]
where $b\in S_3$, $x,y\in V$, and brackets denote elements
of the exterior factors of the Koszul complex.
By \cite[Theorem 5.2]{BCR2}, we have
\[
    (Z_4)_{20}=L_1^4,\qquad
    S_1(Z_5)_{24}\subseteq(Z_5)_{25}=L_1^5.
\]
This reduces our problem to studying products of explicit
one-cycles with other Koszul cycles.

\medskip
\noindent\textit{Step 2. Transfer identities and reduction
to small dimensions.}
The cycles spanning $L_1$ are alternating in two linear
forms. In Definition~\ref{def:det}, we introduce their
higher analogues, the determinantal cycles, parametrized
by $r$ cubic forms and an alternating block of $r+1$
linear forms. Their linear span $L_r$ is contained in
$(Z_r)_{4r+1}$; we also set $L_0=S_1$.

The transfer identities (Lemma~\ref{lem:transfer}) show
that alternating the moving block of a cycle in $L_r$
together with a linear input from another cycle in $L_s$
produces a linear combination of products in
$L_{r+1}L_{s-1}$. On the other hand, a representation-theoretic
argument shows that if a natural multilinear map is alternating
in a block of $h$ inputs and its further alternation with
each other input vanishes, then its image contains only
Schur modules indexed by partitions with at most $h$ rows.
To prove its vanishing it therefore suffices to test it
on vector spaces of dimension $h$ (Corollary~\ref{cor:small}).

Combining these observations with $H_4(\m^4)=0$ in two
variables, we obtain
\[
    L_1^4\subseteq B_4+S_1L_2L_1^2.
\]
Thus, modulo boundaries, four one-cycles can be replaced
by a two-cycle, two one-cycles, and a linear coefficient.
Put $B=(B_9)_{44}$. Applying this containment repeatedly to
the product in Step 1, we obtain
\[
\begin{aligned}
    (Z_9)_{44}
    &=L_1^4(Z_5)_{24}\\
    &\subseteq B+L_2L_1^7\\
    &\subseteq B+S_1L_2^2L_1^5\\
    &\subseteq B+S_2L_2^3L_1^3.
\end{aligned}
\]
It remains to show that $S_2L_2^3L_1^3\subseteq B_9$.

\medskip
\noindent\textit{Step 3. Reduction to an exchange identity.}
Distinguish the alternating block of three linear forms
in one of the two-cycles in $S_2L_2^3L_1^3$. The transfer
identities show that any further alternation is zero or
belongs to one of the spaces
\[
    S_3L_3L_2^2L_1^2,\qquad S_2L_3L_2L_1^4.
\]
The second is contained in the first modulo boundaries
by Step 2. Since $(H_9)_{44}=0$ in three variables, the
desired vanishing therefore follows if we can show
$S_3L_3L_2^2L_1^2\subseteq B_9$. As $B_6L_3\subseteq B_9$,
it suffices to establish
\[
    S_3L_2^2L_1^2\subseteq B_6.
\]
This product has homological degree $6$ and internal
degree $3+2\cdot9+2\cdot5=31$.

Applying the same argument once more, the only possibly
nonzero further alternations belong to
\[
    S_4L_3L_2L_1,\qquad S_3L_3L_1^3.
\]
The first space consists of boundaries because $\m^4$
annihilates Koszul homology. Since $(H_6)_{31}=0$
in three variables, we are left with the containment
\[
    S_3L_3L_1^3\subseteq B_6.
\]
Both vanishings in three variables used in this step
follow from the duality for Koszul homology and the
estimate on the dimension of the space of coefficients
of a nonzero cycle in \cite[Propositions 4.4 and 4.6]{BCR1};
see Lemma~\ref{lem:small}.

\medskip
\noindent\textit{Step 4. Exchange of cubic forms.}
The containment $S_3L_3L_1^3\subseteq B_6$ is the main
technical step. Here, instead of alternating individual
linear inputs, we study the exchange of cubic labels.

First, we show that the image of $S_3L_1^3$ in $(H_3)_{18}$
is isomorphic to $\Schur_{(9,9)}V$. The partition $(9,9)$
arises from the case of two variables: the cubic exchange
identity makes the product alternating in four cubic
forms, and for $\dim V=2$ we have
\[
    \bigwedge^4 S_3\otimes
    \left(\bigwedge^2 V\right)^{\otimes3}
    \simeq(\det V)^{6+3}=\Schur_{(9,9)}V.
\]
Multiplying by a determinantal three-cycle introduces
three additional cubic labels. We study the operators
that exchange the distinguished cubic label with these
additional labels, after projecting onto the summand
corresponding to $\Schur_{(9,9)}V$. Pieri's rule and a
trace computation show that each compressed exchange
operator has eigenvalues bounded below by $-1/9$.
Consequently, the sum of the identity and the three
compressed exchange operators is positive definite,
since $1-3/9>0$. The cubic exchange identity then
forces the product to vanish in homology. This finishes
the proof by Steps 1--3.

\medskip
\noindent\textit{Higher Veronese embeddings.}
Several ingredients of the proof are not specific to
$d=4$. We formulate the determinantal cycles and the
transfer and exchange identities for arbitrary $d\geq3$,
replacing cubic forms by forms of degree $d-1$.
In particular, $L_r\subseteq(Z_r)_{rd+1}$, and
Proposition~\ref{prop:four} gives
\[
    L_1^d\subseteq B_d+S_1L_2L_1^{d-2}.
\]
This uses the vanishing of $H_d(\m^d)$ in two variables.

One consequence is a reduction of the conjecture to
the quadratic strand at the critical homological degree.
Indeed, put $p=3d-3$. By \cite[Theorem 5.2]{BCR2},
\[
    (Z_p)_{(p+3)d}=S_3L_1^p,
\]
since $(p+3)d=p(d+1)+3$. Each application of the preceding containment replaces
two one-cycles by a two-cycle and a linear coefficient.
Since there are at least $d$ one-cycles at each of the
first $d-3$ applications, we obtain
\[
    S_3L_1^p\subseteq B_p+S_dL_2^{d-3}L_1^{d+3}
    \subseteq B_p.
\]
The last containment follows because $\m^d$ annihilates
Koszul homology. In higher internal degrees the
cycles are generated by polynomial multiples of
$(Z_p)_{(p+3)d}$, again by \cite[Theorem 5.2]{BCR2}.
Hence $H_p(\m^d)_j=0$ for $j\geq(p+3)d$.
Using the Cohen--Macaulay property as in Step 1, and
split inclusions for spaces of small dimension, it
remains to establish
\[
    H_{3d-3}(\m^d)_{(3d-1)d}=0.
\]

One obstacle to extending our proof is the initial
product decomposition in Step 1. For $d\geq4$, the
regularity bounds in \cite{BCR1} give
\[
    \reg Z_d+\reg Z_{2d-3}
    \leq(3d-3)(d+1)-1=3d^2-4,
\]
whereas the critical internal degree is $(3d-1)d=3d^2-d$.
These coincide for $d=4$, but the same bounds do not justify
this decomposition for $d>4$. A different splitting
is possible for $d=5$: the bounds give
$2\reg Z_6\leq70=(12+2)5$, so that
$(Z_{12})_{70}=(Z_6)_{35}^2$. The difficulty is then to
understand the latter cycles.

The first part of the exchange argument also generalizes
(Proposition~\ref{prop:projector}): the image of
$S_{d-1}L_1^{d-1}$ in homology is the Schur module
$\Schur_{(a,a)}V$, where
\[
    a=\frac{d(d-1)}{2}+(d-1).
\]
The two summands arise from the determinant of the space
of binary forms of degree $d-1$ and the $d-1$ alternating
pairs, respectively. Thus the partition $(9,9)$ is
the fourth-Veronese instance of a general construction.
To extend the proof to higher degrees, one still needs
suitable product decompositions and exchange estimates.

\section{Koszul cycles and the reduction of the main theorem}
\label{sec:cycles}
We begin with constructions valid for arbitrary $d\geq3$.
Put $T=\Sym(S_d)$ and $R=S^{(d)}$. The canonical map
$T\to R$ is surjective, and $R$ is normal: it is the
invariant ring of the scalar action of the $d$th roots
of unity on $S$. Moreover, for a basis $x_1,\ldots,x_n$
of $V$, the ring $R$ is free over $k[x_1^d,\ldots,x_n^d]$,
with basis the monomials of degree divisible by $d$ whose
exponents are at most $d-1$. Hence $R$ is Cohen--Macaulay,
and the embedding is projectively normal.

In the Koszul complex $K=K(\m^d,S)$, we use the original
grading in $S$. We write $[f_1,\ldots,f_p]$ for a wedge
of forms in $S_d$. The differential is
\begin{equation}\label{eq:differential}
\partial(g[f_1,\ldots,f_p])
=\sum_{i=1}^p(-1)^{i-1}gf_i[f_1,\ldots,\widehat f_i,\ldots,f_p].
\end{equation}
Set $Z_p=\ker\partial_p$, $B_p=\im\partial_{p+1}$ and
$H_p=Z_p/B_p$ for the fixed value of $d$.
We denote the homology class of a cycle $z$ by $[z]_H$.
Multiplication uses the polynomial product on coefficients
and the exterior product on wedges. The derivation rule implies
\begin{equation}\label{eq:boundaries}
    B_iZ_j\subseteq B_{i+j},\qquad \m^d Z_i\subseteq B_i.
\end{equation}
Indeed, for $a\in K_{i+1}$, $z\in Z_j$ and $f\in S_d$,
we have $\partial(az)=\partial(a)z$ and $\partial([f]z)=fz$.
Products of vector subspaces of the Koszul algebra denote
the linear spans of products of their elements.

Recall from \eqref{eq:tor-koszul-general} that
\begin{equation}\label{eq:tor-koszul}
    \Tor_p^T(R,k)_j\simeq(H_p)_{dj}.
\end{equation}
We first recall the linear syzygies of $\m^d$.
Two degree-$d$ monomials with a common factor of degree
$d-1$ give a linear relation. Accordingly, for
$b\in S_{d-1}$ and $x,y\in S_1$, the element
\[
    z_b(x,y)=x[by]-y[bx]
\]
is a one-cycle. Such elements generate $Z_1$ as an
$S$-module by \cite[Remark 3.2]{BCR1}.

The following construction, essentially due to Bruns, Conca
and R\"omer \cite[Lemma 3.4]{BCR1}, generalizes these one-cycles
to higher homological degrees.

For an ordered tuple $X=(x_0,\ldots,x_r)$ of linear forms,
we denote by $\Alt_X$ the alternation operator with respect
to the entries of $X$. More precisely, for an expression $F(X)$,
we set
\[
    \Alt_X F(X)
    =
    \sum_{\sigma\in\SymGroup_{r+1}}
    \sgn(\sigma)
    F(x_{\sigma(0)},\ldots,x_{\sigma(r)}),
\]
where all other variables appearing in $F$ are kept fixed.
Note that we use the signed sum rather than the normalized
alternation operator.

\begin{definition}[Determinantal cycles]\label{def:det}
For forms $\bb=(b_1,\ldots,b_r)$ in $S_{d-1}$ and linear
forms $X=(x_0,\ldots,x_r)$ put
\begin{equation}\label{eq:det}
\begin{aligned}
D_{\bb}(X)
&=\Alt_X\big(x_0[b_1x_1,\ldots,b_rx_r]\big)\\
&=\sum_{\sigma\in\SymGroup_{r+1}}\sgn(\sigma)
x_{\sigma(0)}[b_1x_{\sigma(1)},\ldots,b_rx_{\sigma(r)}].
\end{aligned}
\end{equation}
Here the permutations act on $\{0,\ldots,r\}$. Let $L_r$ be the $k$-linear span of these elements and put $D_{\varnothing}(x)=x$, $L_0=S_1$. In particular, $D_b(x,y)=z_b(x,y)$.
We call $X$ the moving block and the $b_i$ the labels.
\end{definition}

By \eqref{eq:differential} and \eqref{eq:det},
\[
\partial D_{\bb}(X)=
\sum_{i=1}^r(-1)^{i-1}b_i\Alt_X
\big(x_0x_i[b_1x_1,\ldots,\widehat{b_ix_i},\ldots,b_rx_r]\big)=0,
\]
since each expression inside the alternation is symmetric in $x_0,x_i$. Hence
\[
    L_r\subseteq (Z_r)_{dr+1}.
\]
By definition, $D_{\bb}(X)$ is alternating in $X$.
It is symmetric in $\bb$, since interchanging two labels
introduces the same sign in the alternation and in the wedge.
We have $Z_1=SL_1$; we do not assume that $L_r$ generates
$Z_r$ for $r>1$.

\begin{lemma}[Exchange identity]\label{lem:cubic}
For $b_0,\ldots,b_r\in S_{d-1}$ one has the chain identity
\begin{equation}\label{eq:cubic}
\sum_{i=0}^r b_iD_{b_0,\ldots,\widehat b_i,\ldots,b_r}(X)=\partial(\Alt_X[b_0x_0,\ldots,b_rx_r]).
\end{equation}
\end{lemma}
\begin{proof}
By the definition of the Koszul differential, we have
\[
\begin{aligned}
&\partial\Alt_X[b_0x_0,\ldots,b_rx_r]\\
&\quad=
\sum_{i=0}^r(-1)^i b_i
\Alt_X\left(x_i[b_0x_0,\ldots,\widehat{b_ix_i},\ldots,b_rx_r]\right)\\
&\quad=
\sum_{i=0}^r(-1)^i b_i
D_{b_0,\ldots,\widehat b_i,\ldots,b_r}
(x_i,x_0,\ldots,\widehat x_i,\ldots,x_r)\\
&\quad=
\sum_{i=0}^r b_i
D_{b_0,\ldots,\widehat b_i,\ldots,b_r}(X),
\end{aligned}
\]
where the last equality follows from the fact that $D_{\bb}(X)$ is alternating in $X$.
\end{proof}

In particular, for $r=1$ we obtain
\[
    cz_b(x,y)+bz_c(x,y)\in B_1
\]
for all $b,c\in S_{d-1}$ and $x,y\in S_1$.

Recall that the Castelnuovo--Mumford regularity of a
finitely generated graded $S$-module $M$ is defined by
\[
    \reg M=\max\{j-i:\beta^S_{i,j}(M)\neq 0\},
\]
where $\beta^S_{i,j}(M)=\dim_k\Tor_i^S(M,k)_j$
denotes the graded Betti numbers of $M$.
In particular, $M$ is generated in degrees at most
$\reg M$.

We now specialize to $d=4$ and establish the following
reduction of the main theorem.

\begin{proposition}\label{prop:reduction}
Suppose $d=4$. Then the following assertions hold.
\begin{enumerate}
\item[(i)] $(Z_9)_{44}=L_1^4(Z_5)_{24}$ and $S_1(Z_5)_{24}\subseteq L_1^5$.
\item[(ii)] If $(Z_9)_{44}\subseteq B_9$ for every finite-dimensional $V$, then Theorem~\ref{thm:main} holds.
\end{enumerate}
\end{proposition}
\begin{proof}
(i) We prove the following three claims.

\medskip
\noindent\textbf{Claim 1.} $(Z_4)_{20}=L_1^4$.
By \cite[Theorem 5.2]{BCR2} and $Z_1=SL_1$,
\[
    (Z_t)_j=(Z_1^t)_j\quad(j\geq5t),
    \qquad (Z_t)_{5t}=L_1^t.
\]
Taking $t=4$ proves the claim.

\medskip
\noindent\textbf{Claim 2.} $S_1(Z_5)_{24}\subseteq L_1^5$.
The preceding equality for $t=5$ gives
\[
    S_1(Z_5)_{24}\subseteq(Z_5)_{25}=L_1^5.
\]

\medskip
\noindent\textbf{Claim 3.} $(Z_9)_{44}=(Z_4)_{20}(Z_5)_{24}$.

By \cite[Lemma 3.1 and Corollary 3.9]{BCR1},
\[
    \reg Z_4\leq20,\qquad \reg Z_5\leq24.
\]
Since $S/\m^4$ is zero-dimensional, \cite[Proposition 5.1(2)]{BCR2} gives the surjectivity of the multiplication map $Z_4\otimes_S Z_5\to Z_9$ in degree $44$. Thus
\[
    (Z_9)_{44}=(Z_4Z_5)_{44}.
\]
The same regularity bounds imply that $Z_4$ and $Z_5$ are generated in degrees at most $20$ and $24$, respectively. If $u\in(Z_4)_a$ and $v\in(Z_5)_b$ are homogeneous generators, then
\[
    S_{44-a-b}uv
    =(S_{20-a}u)(S_{24-b}v)
    \subseteq (Z_4)_{20}(Z_5)_{24}.
\]
It follows that $(Z_4Z_5)_{44}\subseteq(Z_4)_{20}(Z_5)_{24}$.
The reverse inclusion is immediate, completing Claim 3.
Together with Claims 1 and 2, this proves (i).

\medskip
(ii) By hypothesis and \cite[Corollary 3.7]{BCR1},
\[
    (H_9)_{44}=0,\qquad (H_9)_j=0\quad (j\geq48).
\]
Combined with \eqref{eq:tor-koszul}, this gives
\[
    \Tor_9^T(R,k)_a=0\quad (a\geq11).
\]
Assume first that $n=\dim V\geq3$. Since $R$ is Cohen--Macaulay,
$\operatorname{pd}_T R=\binom{n+3}{4}-n\geq9$. For each $i$ in its resolution, let
\[
    t_i=\max\{j: \beta^T_{i,j}(R)\neq0\},
    \qquad \beta^T_{i,j}(R)=\dim_k\Tor_i^T(R,k)_j.
\]
The above vanishing gives $t_9\leq10$. By Boij--S\"oderberg theory \cite{BS,ES}, the Betti table of a
Cohen--Macaulay module is a positive linear combination of pure
Betti tables of the same codimension. Since the shifts in each
pure table are strictly increasing, it follows that
$t_0<t_1<\cdots<t_{\operatorname{pd}_T R}$
(cf. \cite[Corollary 5.3]{BCR2}). Hence
\[
    t_p\leq t_9-(9-p)\leq p+1\qquad(0\leq p\leq9).
\]
Since the embedding is projectively normal, it satisfies property $N_9$.

If $\dim V<3$, take a split inclusion $V\hookrightarrow V'$ with $\dim V'=3$. By functoriality, $H_p(\m^4,S)$ is a graded direct summand of the corresponding Koszul homology for $\Sym V'$. Thus the same vanishings hold for $V$.
\end{proof}

\section{Alternation of products of Koszul cycles}
\label{sec:alternation}
We return to arbitrary $d\geq3$. When alternating linear inputs in a product of cycles,
we express each polynomial coefficient and each label as
a product of separately named linear forms. Such products span the relevant symmetric
powers. All alternations are taken on input positions before
specializing the linear forms; the positions remain distinct
even if some of the forms coincide. For an ordered tuple $Y$, we denote by $Y_{\widehat j}$ the tuple obtained by deleting its $j$th entry. We use $(X,t)$ and $(\bb,b)$ to denote concatenation.

\begin{lemma}[Transfer identities]\label{lem:transfer}
Let $r,s\geq 1$, $X=(x_0,\ldots,x_r)$ and let $t$ be an additional linear input. In $\Alt_{X,t}$ the order is $x_0,\ldots,x_r,t$.

\noindent (i) For $b\in S_{d-1}$,
\[
    \Alt_{X,t}(D_{\bb}(X)[bt])=(r+1)!D_{\bb,b}(X,t).
\]

\noindent (ii) If $t$ is a moving entry of a second determinant, put it first, with $Y=(y_1,\ldots,y_s)$ and $\cc=(c_1,\ldots,c_s)$. Then
\[
\Alt_{X,t}(D_{\bb}(X)D_{\cc}(t,Y))=-(r+1)!\sum_{j=1}^s D_{\bb,c_j}(X,t)D_{\cc_{\widehat j}}(Y).\]

\noindent (iii) If $t$ occurs in a label $tq$ of a second determinant,
put that label first. For $q\in S_{d-2}$, $\cc'=(c_2,\ldots,c_s)$ and $Y=(y_0,\ldots,y_s)$,
\[
\begin{aligned}
\Alt_{X,t}(D_{\bb}(X)D_{tq,\cc'}(Y))=(r+1)!\sum_{j=0}^s(-1)^{j+1}D_{\bb,qy_j}(X,t)D_{\cc'}(Y_{\widehat j}).
\end{aligned}
\]
In both (ii) and (iii), the alternating sum belongs to $L_{r+1}L_{s-1}$. If $t$ belongs to a free polynomial coefficient or to
a label of the distinguished determinant itself, alternation gives zero.
\end{lemma}

\begin{proof}
(i) Since $D_{\bb}(X)=\Alt_X(x_0[b_1x_1,\ldots,b_rx_r])$ and
\[
    \Alt_{X,t}\Alt_X=(r+1)!\Alt_{X,t},
\]
we obtain
\[
\begin{aligned}
\Alt_{X,t}(D_{\bb}(X)[bt])
&=(r+1)!\Alt_{X,t}
   \big(x_0[b_1x_1,\ldots,b_rx_r,bt]\big)\\
&=(r+1)!D_{\bb,b}(X,t).
\end{aligned}
\]

(ii) Expanding $D_{\cc}(t,Y)$ according to the position of $t$ gives
\[
D_{\cc}(t,Y)=t\Alt_Y[c_1y_1,\ldots,c_sy_s]
-\sum_{j=1}^s[c_jt]D_{\cc_{\widehat j}}(Y).
\]
Indeed, placing $t$ in the $j$th wedge slot and then moving $[c_jt]$ to the first slot gives the sign $(-1)^j(-1)^{j-1}=-1$.

Since $\Alt_{X,t}(tD_{\bb}(X))=0$, the above expansion and (i) yield
\[
\begin{aligned}
\Alt_{X,t}\big(D_{\bb}(X)D_{\cc}(t,Y)\big)
&=-\sum_{j=1}^s \Alt_{X,t}(D_{\bb}(X)[c_jt])
                     D_{\cc_{\widehat j}}(Y)\\
&=-(r+1)!\sum_{j=1}^s D_{\bb,c_j}(X,t)D_{\cc_{\widehat j}}(Y).
\end{aligned}
\]

(iii) Expanding $D_{tq,\cc'}(Y)$ according to the first wedge slot gives
\[
D_{tq,\cc'}(Y)=\sum_{j=0}^s(-1)^{j+1}[(qy_j)t]
                                         D_{\cc'}(Y_{\widehat j}).
\]
Therefore, by (i),
\[
\begin{aligned}
&\Alt_{X,t}\big(D_{\bb}(X)D_{tq,\cc'}(Y)\big)\\
&\quad=\sum_{j=0}^s(-1)^{j+1}\Alt_{X,t}(D_{\bb}(X)[(qy_j)t])
                                          D_{\cc'}(Y_{\widehat j})\\
&\quad=(r+1)!\sum_{j=0}^s(-1)^{j+1}D_{\bb,qy_j}(X,t)
                                          D_{\cc'}(Y_{\widehat j}).
\end{aligned}
\]
The stated containments follow from (ii) and (iii).
For the remaining assertion, expand $D_{\bb}(X)$ as in \eqref{eq:det}. If $t$ belongs to a polynomial coefficient, each term has a symmetric pair $tx_{\sigma(0)}$ in that coefficient. If $b_i=tq$, each term has a symmetric pair $tx_{\sigma(i)}$ in the $i$th degree-$d$ form. In either case the further alternation is zero.
\end{proof}

\subsection{A bound on the number of rows}
We recall some notation from the representation theory of
symmetric and general linear groups (see \cite{FH}).
For a partition $\lambda\vdash N$, let $[\lambda]$ denote
the corresponding irreducible representation (Specht module)
of $\SymGroup_N$, and $\Schur_\lambda V$ the corresponding
Schur module for $\GL(V)$. Let $\ell(\lambda)$ be the number
of nonzero parts, or rows, of $\lambda$. In particular,
$\Schur_\lambda V=0$ if $\ell(\lambda)>\dim V$. Write
\[
    \ct(\lambda)=\sum_{(i,j)\in\lambda}(j-i)
\]
for the sum of the contents of its boxes. If $A\subseteq\{1,\ldots,N\}$, let $\SymGroup_A$ be the permutations of $A$ fixing its complement and put
$\Alt_A=\sum_{\sigma\in\SymGroup_A}\sgn(\sigma)\sigma$ in the group algebra $\C[\SymGroup_N]$.

The following lemma explains how an alternation condition bounds
the number of rows. Its proof is a sign-twisted version of the
content calculation in \cite[proof of Theorem 6.1]{Raicu}.

\begin{lemma}[Alternating block]\label{lem:altblock}
Let $v$ belong to a complex $\SymGroup_N$-module and
transform by the sign character of $\SymGroup_X$, where
$X$ is a set of $h\geq1$ positions. If $\Alt_{X,t}v=0$ for every $t\notin X$, then all constituents of $\C[\SymGroup_N]v$ have at most $h$ rows.
\end{lemma}
\begin{proof}
We may assume that $X=\{1,\ldots,h\}$. Since $v$ transforms by the sign character on $X$, the coset decomposition of $\SymGroup_{X\cup\{t\}}$ relative to $\SymGroup_X$ gives
\[
    0=\Alt_{X,t}v=h!\left(1-\sum_{i=1}^h(it)\right)v
    \qquad(t\notin X).
\]
For a subset $A$, denote by $C_A$ the sum of all transpositions in $\SymGroup_A$. Summing over $t\notin X$, we obtain
\[
    (C_{\{1,\ldots,N\}}-C_X-C_{X^c})v=(N-h)v.
\]

By the content formula \cite[Lemma 2.3 in the arXiv version]{EM}, the class sum of transpositions acts on $[\lambda]$ by $\ct(\lambda)$. Decompose $v$ into its components in the $[\lambda]$-isotypic
subspaces and then into the $\sgn\otimes[\mu]$-isotypic
subspaces for the restriction to
$\SymGroup_X\times\SymGroup_{X^c}$.
For each nonzero component, the preceding equality gives
\begin{equation}\label{eq:content}
    \ct(\lambda)-\ct(\mu)+\binom h2=N-h.
\end{equation}
By Frobenius reciprocity and the vertical Pieri rule, $\lambda/\mu$ consists of $h$ boxes in distinct rows, say $i_1<\cdots<i_h$. Hence
\[
\begin{aligned}
\ct(\lambda)-\ct(\mu)+\binom h2
&=\sum_{j=1}^h(\mu_{i_j}+1-i_j)+\binom h2\\
&=\sum_{j=1}^h\mu_{i_j}-\sum_{j=1}^h(i_j-j)\\
&\leq |\mu|=N-h.
\end{aligned}
\]
By \eqref{eq:content}, equality holds, so $i_j=j$ for all $j$ and $\mu_i=0$ for $i>h$. Thus $\ell(\lambda)\leq h$, as desired.
\end{proof}

\begin{corollary}[Testing in small dimension]\label{cor:small}
Let $Q$ be a homogeneous polynomial functor and let $f_V:V^{\otimes N}\to Q(V)$ be a linear map natural in $V$ (equivalently a natural multilinear construction in $N$ vector inputs). Suppose $f_V$ is alternating in $h$ specified input positions and its alternation with any further position is zero in $Q(V)$. Its image has only Schur summands of length at most $h$. If $f_{\C^h}=0$, then $f_V=0$ for every $V$.
\end{corollary}
\begin{proof}
By Schur--Weyl duality,
\begin{equation}\label{eq:schur-weyl}
    V^{\otimes N}=\bigoplus_{\lambda\vdash N}\Schur_\lambda V\otimes[\lambda],
\end{equation}
where $\Schur_\lambda V=0$ if $\ell(\lambda)>\dim V$.
Let $\SymGroup_N$ act on the space of maps
$V^{\otimes N}\to Q(V)$ by precomposition with inverse place
permutations. By Lemma~\ref{lem:altblock}, every constituent
of the cyclic $\SymGroup_N$-module generated by $f_V$ has at
most $h$ rows. Let $e_\lambda$ denote the central idempotent
of $\C[\SymGroup_N]$ that projects onto the sum of all
copies of $[\lambda]$ in a representation. The row bound
then gives
\[
    f_V\circ e_\lambda=0\qquad(\ell(\lambda)>h),
\]
since Specht modules are self-dual. In particular, by $\GL(V)$-equivariance, the image of $f_V$ has only Schur summands of length at most $h$.

Now assume $f_{\C^h}=0$ and $\dim V\geq h$. Fix an $h$-dimensional subspace $U\subseteq V$. By the naturality of \eqref{eq:schur-weyl} and
irreducibility of the Schur modules, the $\GL(V)$-translates
of $U^{\otimes N}$ span
\[
    \bigoplus_{\ell(\lambda)\leq h}\Schur_\lambda V\otimes[\lambda].
\]
By naturality, $f_V$ is zero on these translates. Since it also kills all summands of length greater than $h$, we have $f_V=0$. If $\dim V<h$, a split inclusion into $\C^h$ gives the same conclusion.
\end{proof}

We will apply this corollary to products of the cycles in Definition~\ref{def:det}, or to their classes in suitable quotients. The differential and products are natural with respect to linear maps of vector spaces; the subspaces by which we quotient are preserved by the induced maps. In particular, the symmetric-group action in the proof is on maps from the tensor power, not on specialized homology classes.

\subsection{Vanishing in small dimensions}
\begin{lemma}\label{lem:small}
In two variables $H_d(\m^d)=0$.
For $d=4$ in three variables, $(H_6)_{31}=(H_9)_{44}=0$.
\end{lemma}
\begin{proof}
Set $n=\dim V$ and $N=\binom{n+d-1}{d}$.
By \cite[Proposition 4.4 and its proof]{BCR1},
\[
    H_p=0\quad(p>N-n),\qquad
    \dim_k(H_p)_j=\dim_k(H_{N-n-p})_{dN-n-j}.
\]
When $n=2$, we have $N=d+1$, and hence $H_d=0$.
When $d=4$ and $n=3$, $N=15$, and the duality gives
\[
    \dim_k(H_6)_{31}=\dim_k(H_6)_{26},
    \qquad
    \dim_k(H_9)_{44}=\dim_k(H_3)_{13}.
\]
By \cite[Proposition 4.6]{BCR1}, a nonzero cycle in
$(Z_p)_{dp+a}$ requires $\dim_k S_a\geq p+1$.
In three variables,
\[
    \dim_k S_2=6<7,\qquad \dim_k S_1=3<4.
\]
Thus $(Z_6)_{26}=(Z_3)_{13}=0$, and the desired
vanishing follows from the preceding duality.
\end{proof}

\begin{proposition}[Products of one-cycles]\label{prop:four}
For $d\geq3$ one has
\begin{equation}\label{eq:general-one}
    L_1^d\subseteq (B_d)_{d(d+1)}+S_1L_2L_1^{d-2}.
\end{equation}
In particular, when $d=4$,
\begin{equation}\label{eq:four}
    L_1^4\subseteq (B_4)_{20}+S_1L_2L_1^2.
\end{equation}
\end{proposition}
\begin{proof}
The product of $d$ one-cycles, with labels in $S_{d-1}$
written as products of linear forms, defines a natural map
\[
    f_V:V^{\otimes d(d+1)}\longrightarrow
    \frac{(Z_d)_{d(d+1)}}{(B_d)_{d(d+1)}+S_1L_2L_1^{d-2}}.
\]
It is alternating in the moving pair $X_1$ of the first
cycle. For any other linear input $t$, Lemma~\ref{lem:transfer}
gives
\[
\Alt_{X_1,t}\left(\prod_{i=1}^d z_{b_i}(X_i)\right)\in
\begin{cases}
    \{0\},&t\text{ occurs in }b_1,\\
    L_2L_0L_1^{d-2}=S_1L_2L_1^{d-2},
      &t\text{ occurs in another cycle}.
\end{cases}
\]
Thus the further alternations vanish in the target of $f_V$.
By Lemma~\ref{lem:small}, $H_d=0$ in two variables, so
$f_{\C^2}=0$. Corollary~\ref{cor:small} with $h=2$
then yields $f_V=0$, which is precisely \eqref{eq:general-one}.
\end{proof}

\section{Exchange of labels}
\label{sec:exchange}
We first study the image of $S_{d-1}L_1^{d-1}$ in homology
for arbitrary $d\geq3$. We then specialize to $d=4$ to
compute the spectrum of the cubic exchange operator.

Put $W=S_{d-1}$ and $J=\bigwedge^2 V$. We identify symmetric
and exterior powers with subspaces of tensor powers via
the normalized symmetrizer and antisymmetrizer, respectively.

Throughout this section, we equip $V=\C^n$ with the standard
Hermitian inner product and $V^{\otimes N}$ with the induced
Hermitian inner product given by
\[
    \left\langle
    v_1\otimes\cdots\otimes v_N,
    u_1\otimes\cdots\otimes u_N
    \right\rangle
    =
    \prod_{i=1}^N\langle v_i,u_i\rangle.
\]
All subspaces of tensor powers are equipped with the
restriction of this inner product. The inner product is
an auxiliary choice; the place-permutation operators
remain $\GL(V)$-equivariant.

For an operator $U$ on a Hermitian space, let $U^*$ denote
its adjoint.
Since the action of $\SymGroup_N$ on $V^{\otimes N}$
preserves the Hermitian inner product, we have
\[
    \sigma^*=\sigma^{-1}
    \quad\text{for all }\sigma\in\SymGroup_N.
\]
In particular, the normalized symmetrizers and
antisymmetrizers are orthogonal projections.

For a self-adjoint operator $U$ and $\alpha\in\mathbb R$,
we write $U\geq\alpha\mathrm{id}$ if
\[
    \langle Uv,v\rangle\geq\alpha\langle v,v\rangle
    \quad\text{for all }v,
\]
or, equivalently, if all its eigenvalues are at least $\alpha$.

The use of Hermitian inner products allows us to estimate
the spectrum of sums of exchange operators, without
requiring these operators to commute. This will be the
main ingredient in the proof of
Proposition~\ref{prop:compressed}.

Put $a=(d-1)(d+2)/2$, and let
\[
\begin{gathered}
E=W^{\otimes d}\otimes J^{\otimes(d-1)},\qquad
\psi:E\longrightarrow(H_{d-1})_{2a},\\
(b_0,\ldots,b_{d-1};X_1,\ldots,X_{d-1})\longmapsto
\left[b_0\prod_{i=1}^{d-1}z_{b_i}(X_i)\right]_H.
\end{gathered}
\]
Here the $X_i$ are decomposable elements of $J$; the expression
extends linearly since each cycle is alternating in its moving pair.
Put $M=\im\psi$, the image in homology of $S_{d-1}L_1^{d-1}$.

\begin{proposition}\label{prop:projector}
The image $M$ is isomorphic to $\Schur_{(a,a)}V$.
More precisely, there is a natural idempotent $P:E\to E$
such that $\psi=\psi P$ and $PE\simeq\Schur_{(a,a)}V$.
For the tensor product Hermitian metric, $P$ is an orthogonal
projection.
\end{proposition}
\begin{proof}
\noindent\textbf{Claim 1.} Every irreducible constituent
of $M$ has at most two rows.

Precompose $\psi$ with the natural surjection
$V^{\otimes2a}\twoheadrightarrow E$ and distinguish the
moving pair $X_1$. By Lemma~\ref{lem:transfer}, the further
alternations of the product satisfy
\[
\Alt_{X_1,t}\left(b_0\prod_{i=1}^{d-1}z_{b_i}(X_i)\right)\in
\begin{cases}
  \{0\},&t\text{ occurs in }b_0\text{ or }b_1,\\
  S_dL_2L_1^{d-3}\subseteq B_{d-1},&
        t\text{ occurs in another cycle}.
\end{cases}
\]
The last containment follows from \eqref{eq:boundaries}.
The claim now follows from Corollary~\ref{cor:small}
with $h=2$.

\medskip
\noindent\textbf{Claim 2.} The map $\psi$ factors through
$AE$, where $A$ is the normalized alternating projector
on the $d$ copies of $W$. The part of $AE$ indexed by
partitions with at most two rows is precisely one copy
of $\Schur_{(a,a)}V$ if $\dim V\geq2$.

For $1\leq i\leq d-1$, let $\sigma_i$ interchange
$b_0$ and $b_i$, leaving the pairs $X_j$ fixed.
By \eqref{eq:cubic} for $r=1$ and \eqref{eq:boundaries},
$\psi\sigma_i=-\psi$. These transpositions generate
$\SymGroup_d$, so
\[
    \psi=\psi A,\qquad
    A=\frac{1}{d!}\sum_{\sigma\in\SymGroup_d}
               \sgn(\sigma)\sigma,\qquad
    AE=\bigwedge^d W\otimes J^{\otimes(d-1)},
\]
where the permutations act on the label blocks.

For $\dim V=2$, the space $W=S_{d-1}$ has basis
$x^{d-1},x^{d-2}y,\ldots,y^{d-1}$. Hence
\[
    \bigwedge^d W\simeq(\det V)^{d(d-1)/2},
    \qquad AE\simeq(\det V)^a=\Schur_{(a,a)}V.
\]
Here the first isomorphism follows by multiplying
the weights of the displayed monomial basis.

To deduce the claim in every dimension, let $Q_E$ be
the product of the normalized symmetrizers on the
$d$ label blocks and the normalized antisymmetrizers on
the $d-1$ moving pairs in $V^{\otimes2a}$.
Thus $Q_E$ is the orthogonal projection onto $E$.
The element $A$ commutes with $Q_E$, since the permutations
of the label blocks preserve $E$ and its orthogonal
complement. Hence $AQ_E$ is a fixed self-adjoint idempotent
in $\C[\SymGroup_{2a}]$ with image $AE$.

By \eqref{eq:schur-weyl}, for any fixed idempotent
$e\in\C[\SymGroup_N]$ we have
\begin{equation}\label{eq:idempotent-image}
    eV^{\otimes N}
    =\bigoplus_{\lambda\vdash N}\Schur_\lambda V\otimes e[\lambda].
\end{equation}
In particular, the multiplicities of the constituents
with at most two rows in $AE$ are determined by the
case $\dim V=2$. This proves the claim.

\medskip
\noindent\textbf{Claim 3.} There is an orthogonal projection
$P$ onto the summand in Claim 2 such that $\psi=\psi P$.

Let $e_{(a,a)}$ be the central idempotent of
$\C[\SymGroup_{2a}]$ corresponding to $[(a,a)]$ and put
\begin{equation}\label{eq:projector}
    P=e_{(a,a)}A\big|_E.
\end{equation}
By Claims 1 and 2 and the $\GL(V)$-equivariance of $\psi$,
we have $\psi=\psi A=\psi e_{(a,a)}A=\psi P$ and
$PE\simeq\Schur_{(a,a)}V$. The central idempotent
$e_{(a,a)}$ is the orthogonal projection onto the
$[(a,a)]$-isotypic subspace of the unitary representation
of $\SymGroup_{2a}$ on $V^{\otimes2a}$.
It commutes with $Q_E$ and $A$, so its restriction to
$E$ is an orthogonal projection commuting with $A$.
Hence $P$ is an orthogonal projection. Its construction from place permutations
also proves its naturality in $V$.

Finally, for $\dim V=2$, the cycle
\[
    y^{d-1}\prod_{i=1}^{d-1} z_{x^{d-i}y^{i-1}}(x,y)
\]
contains the term
\[
    x^{d-1}y^{d-1}
       [x^{d-1}y,x^{d-2}y^2,\ldots,xy^{d-1}]
\]
with coefficient one. This term has coefficient zero
in every boundary: a further, distinct degree-$d$
monomial would have to divide $x^{d-1}y^{d-1}$, but
the only such monomials are already the wedge factors.
Thus the cycle is not a boundary. Its homology class
remains nonzero under any split inclusion into a
larger vector space. Hence $\psi$ is nonzero on $PE$
if $\dim V\geq2$. By irreducibility,
$M\simeq PE\simeq\Schur_{(a,a)}V$. If $\dim V<2$,
both spaces are zero.
\end{proof}

\subsection{The spectrum of the cubic exchange operator}
From now on, $d=4$, so that $a=9$, $W=S_3$, and
$E=W^{\otimes4}\otimes J^{\otimes3}$.
On $E\otimes W$, let $\tau$ interchange the $b_0$-slot
with the last copy of $W$. Since $\tau$ is a unitary
involution, $\tau^*=\tau$. Put
$\widetilde P=P\otimes\mathrm{id}_W$ and consider the
compression
\[
    T_0=\widetilde P\tau\widetilde P\big|_{PE\otimes W}.
\]
As $\widetilde P$ is an orthogonal projection,
$T_0$ is self-adjoint. Note that $\tau$ need not preserve
$PE\otimes W$, and $T_0$ need not be an involution.

\begin{lemma}[Spectrum of the compression]\label{lem:spectrum}
For $j=0,1,2,3$, the eigenvalues of $T_0$ on the corresponding
nonzero summands $\Schur_{(12-j,9,j)}V$ of $PE\otimes W$ are, respectively,
\begin{equation}\label{eq:spectrum}
\frac14,\qquad -\frac19,\qquad\frac1{24},\qquad-\frac1{84}.
\end{equation}
In particular $T_0\geq-\frac19\mathrm{id}$ as a Hermitian operator.
\end{lemma}
\begin{proof}
By the horizontal Pieri rule \cite[Appendix A]{FH},
we have
\[
    PE\otimes W
    \simeq \bigoplus_{j=0}^3
    \Schur_{(12-j,9,j)}V,
\]
where the zero summands are omitted. Since $T_0$ is
$\GL(V)$-equivariant and this decomposition is
multiplicity-free, Schur's lemma implies that $T_0$
acts on each nonzero summand
$\Schur_{(12-j,9,j)}V$ by a scalar $e_j$.
The scalars do not depend on $\dim V$ whenever the
corresponding summands are nonzero. Indeed, realize
$PE\otimes W$ as the image of the fixed idempotent
$p=(e_{(9,9)}AQ_E)Q_W$ on $V^{\otimes21}$, where $Q_W$ is
the normalized symmetrizer on the last cubic block.
If $s$ interchanges the first and last cubic blocks,
then $T_0=psp$ on that image. By \eqref{eq:idempotent-image},
$e_j$ is the scalar of $psp$ on the one-dimensional
space $p[(12-j,9,j)]$, independent of $V$.

We claim that
\begin{equation}\label{eq:trace}
    \operatorname{tr}T_0=\dim PE.
\end{equation}
Indeed, write $E=W\otimes E'$, where the first factor
corresponds to the distinguished cubic slot.
Let $(v_a)$ be an orthonormal basis of $PE$ and
$(w_i)$ an orthonormal basis of $W$. Write
\[
    v_a=\sum_i w_i\otimes u_{ai},
    \qquad u_{ai}\in E'.
\]
Since $\tau$ interchanges the first and last copies
of $W$, we have
\[
\begin{aligned}
\operatorname{tr}T_0
&=\sum_{a,i}
 \langle T_0(v_a\otimes w_i),v_a\otimes w_i\rangle\\
&=\sum_{a,i}
 \langle \tau(v_a\otimes w_i),v_a\otimes w_i\rangle\\
&=\sum_{a,i}\|u_{ai}\|^2\\
&=\sum_a\|v_a\|^2
 =\dim PE.
\end{aligned}
\]
Since $PE\simeq\Schur_{(9,9)}V$, it follows that
\begin{equation}\label{eq:trace-system}
    \sum_{j=0}^3 e_j
    \dim\Schur_{(12-j,9,j)}V
    =\dim\Schur_{(9,9)}V.
\end{equation}

Using the Weyl dimension formula (see \cite{FH})
\[
    \dim\Schur_\lambda\C^n
    =
    \prod_{1\leq i<k\leq n}
    \frac{\lambda_i-\lambda_k+k-i}{k-i},
\]
we obtain the following table:
\[
\begin{array}{c|r|rrrr}
n &(9,9)&(12,9)&(11,9,1)&(10,9,2)&(9,9,3)\\
\hline
2&1&4&0&0&0\\
3&55&280&162&80&28\\
4&1210&7700&8316&5720&2464\\
5&15730&123200&187110&160160&80080
\end{array}
\]
Substitution into \eqref{eq:trace-system} gives
$4e_0=1$ and, after eliminating $e_0$ and dividing
out common factors,
\[
\begin{aligned}
    81e_1+40e_2+14e_3&=-\tfrac{15}{2},\\
    378e_1+260e_2+112e_3&=-\tfrac{65}{2},\\
    1701e_1+1456e_2+728e_3&=-137.
\end{aligned}
\]
Solving yields
\[
    e_0=\frac14,\qquad
    e_1=-\frac19,\qquad
    e_2=\frac1{24},\qquad
    e_3=-\frac1{84}.
\]
In particular, $T_0\geq-\frac19\mathrm{id}$.
\end{proof}

\begin{proposition}[Compressed exchange]\label{prop:compressed}
For $1\leq r\leq8$,
\begin{equation}\label{eq:compressed}
S_3L_1^3L_r\subseteq B_{3+r}.
\end{equation}
In particular $S_3L_3L_1^3\subseteq B_6$.
\end{proposition}
\begin{proof}
Consider the map
\[
    \Phi:\mathcal D=E\otimes W^{\otimes r}\otimes
        \bigwedge^{r+1}V\longrightarrow (H_{3+r})_{4r+19}
\]
defined by
\[
    (b_0,b_1,b_2,b_3;X_1,X_2,X_3;\cc;Y)
    \longmapsto
    \left[b_0\prod_{i=1}^3z_{b_i}(X_i)D_{\cc}(Y)\right]_H.
\]
Its image is the subspace represented by $S_3L_1^3L_r$ in homology.
Put $P'=P\otimes\mathrm{id}$ and let $\tau_i$ interchange
the cubic slots $b_0$ and $c_i$. The map $\Phi$ factors as $\psi$ on $E$ tensored with the
map defined by $D_{\cc}(Y)$, followed by multiplication
in homology. Proposition~\ref{prop:projector} therefore
gives $\Phi=\Phi P'$. By the cubic exchange identity
\eqref{eq:cubic} and the symmetry of $D_{\cc}(Y)$ in its
labels, we also have
\[
    \Phi\left(\mathrm{id}+\sum_{i=1}^r\tau_i\right)=0.
\]

On $P'\mathcal D$ the operator $P'\tau_iP'$ is $T_0$ tensored with identity maps, after reordering the extra factors. By Lemma~\ref{lem:spectrum}, it follows that
\[
    P'\left(\mathrm{id}+\sum_{i=1}^r\tau_i\right)P'
       \big|_{P'\mathcal D}
    \ \geq\left(1-\frac r9\right)\mathrm{id}_{P'\mathcal D}.
\]
Denote the operator on the left by $A_r$. Since $r\leq8$, it is positive definite and therefore invertible. On the other hand, on $P'\mathcal D$ the two identities
for $\Phi$ give
\[
    \Phi A_r
    =\Phi\left(\mathrm{id}+\sum_{i=1}^r\tau_i\right)P'
    =0.
\]
Consequently $\Phi$ vanishes on $P'\mathcal D$, and hence on $\mathcal D$ since $\Phi=\Phi P'$. This is precisely the desired containment \eqref{eq:compressed}.
\end{proof}

\section{Proof of the main theorem}
\label{sec:proof}
We now prove the remaining two containments from Step 3
of the outline, starting with the degree-$31$ product.

\begin{proposition}[The degree-31 product]\label{prop:degree31}
One has
\begin{equation}\label{eq:F}
S_3L_2^2L_1^2\subseteq B_6.
\end{equation}
Consequently
\begin{equation}\label{eq:E}
S_3L_3L_2^2L_1^2\subseteq B_9.
\end{equation}
\end{proposition}
\begin{proof}
The space $S_3L_2^2L_1^2$ is spanned by products
\[
    F=cD_1(X)D_2(Y)A_1A_2,
\]
where $c\in S_3$, the $D_i$ are determinantal cycles
in $L_2$ with moving blocks $X,Y$, and the $A_i$ are
determinantal cycles in $L_1$.
Since $L_r\subseteq(Z_r)_{4r+1}$, these products lie in
$(Z_6)_{31}$. Expressing $c$ and each cubic label as a
product of three linear forms, we obtain
$3+2\cdot9+2\cdot5=31$ linear inputs. Thus there is a
natural map
\[
    f_V:V^{\otimes31}\longrightarrow(H_6)_{31}
\]
sending these inputs to $[F]_H$. The desired containment
is equivalent to $f_V=0$.

The map $f_V$ is alternating in the triple $X$.
For any further linear input $t$, Lemma~\ref{lem:transfer} gives the following containments:
\[
\Alt_{X,t}F\in
\begin{cases}
    \{0\},&t\text{ occurs in }c\text{ or in the labels of }D_1,\\
    S_4L_3L_2L_1,&t\text{ occurs in }A_1\text{ or }A_2,\\
    S_3L_3L_1^3,&t\text{ occurs in }D_2.
\end{cases}
\]
By \eqref{eq:boundaries} and Proposition~\ref{prop:compressed}, respectively,
\[
    S_4L_3L_2L_1\subseteq B_6,
    \qquad S_3L_3L_1^3\subseteq B_6.
\]
Thus all the additional alternations of $f_V$ vanish. Since $(H_6)_{31}=0$ in three variables by Lemma~\ref{lem:small}, Corollary~\ref{cor:small} with $h=3$ yields $f_V=0$. This proves \eqref{eq:F}. Multiplying by $L_3\subseteq Z_3$ and using \eqref{eq:boundaries} gives \eqref{eq:E}.
\end{proof}

\begin{proposition}[The degree-44 product]\label{prop:degree44}
One has
\begin{equation}\label{eq:degree44}
S_2L_2^3L_1^3\subseteq B_9.
\end{equation}
\end{proposition}
\begin{proof}
The space $S_2L_2^3L_1^3$ is spanned by products
\[
    F=uvD_1(X)D_2(Y)D_3(Z)A_1A_2A_3,
\]
where $u,v\in V$, the $D_i$ are determinantal cycles
in $L_2$, and the $A_i$ are determinantal cycles in $L_1$.
Each product lies in $(Z_9)_{44}$. As above, products
of three linear forms for the cubic labels give
$2+3\cdot9+3\cdot5=44$ linear inputs and a natural map
\[
    f_V:V^{\otimes44}\longrightarrow(H_9)_{44},
\]
sending these inputs to $[F]_H$.
It suffices to show that $f_V=0$.

The map is alternating in the triple $X$.
For any further linear input $t$, Lemma~\ref{lem:transfer} gives
\[
\Alt_{X,t}F\in
\begin{cases}
    \{0\},&t\text{ occurs in }uv\text{ or in the labels of }D_1,\\
    S_3L_3L_2^2L_1^2,&t\text{ occurs in a one-cycle }A_i,\\
    S_2L_3L_2L_1^4,&t\text{ occurs in }D_2\text{ or }D_3.
\end{cases}
\]
The second case is a boundary by \eqref{eq:E}, and in the third case, by \eqref{eq:four} and \eqref{eq:E},
\[
    S_2L_3L_2L_1^4
    \subseteq (B_9)_{44}+S_3L_3L_2^2L_1^2
    \subseteq B_9.
\]
It follows that all the additional alternations of $f_V$ vanish. By Lemma~\ref{lem:small}, $f_{\C^3}=0$. Applying Corollary~\ref{cor:small} with $h=3$, we obtain $f_V=0$, which proves \eqref{eq:degree44}.
\end{proof}

\begin{proof}[Proof of Theorem~\ref{thm:main}]
Put $B=(B_9)_{44}$. By Proposition~\ref{prop:reduction}(i) and Proposition~\ref{prop:four}, using $B_iZ_j\subseteq B_{i+j}$, we obtain
\[
\begin{aligned}
 (Z_9)_{44}
 &=L_1^4(Z_5)_{24}\\
 &\subseteq B+S_1L_2L_1^2(Z_5)_{24}\\
 &\subseteq B+L_2L_1^7\\
 &\subseteq B+S_1L_2^2L_1^5\\
 &\subseteq B+S_2L_2^3L_1^3\\
 &\subseteq B.
\end{aligned}
\]
The second containment uses $S_1(Z_5)_{24}\subseteq L_1^5$;
the next two use Proposition~\ref{prop:four}, and the last
follows from Proposition~\ref{prop:degree44}.
Thus $(H_9)_{44}=0$, and Proposition~\ref{prop:reduction}(ii)
finishes the proof.
\end{proof}

\subsection*{Acknowledgments}
We acknowledge the use of ChatGPT 6.2 Sol in outlining a general strategy for the proof of the main theorem. This serves as a replacement for our preprint on the same result from over 10 years ago, which contained an unverified dimension count.

\end{document}